\documentclass[12pt,reqno]{article}

\usepackage[usenames]{color}
\usepackage{amssymb}
\usepackage{amsmath}
\usepackage{amsthm}
\usepackage{amsfonts}
\usepackage{amscd}
\usepackage{graphicx}
\usepackage{diagbox}
\usepackage{array}
\usepackage{float}
\usepackage{booktabs}

\usepackage[colorlinks=true,
linkcolor=webgreen,
filecolor=webbrown,
citecolor=webgreen]{hyperref}

\definecolor{webgreen}{rgb}{0,.5,0}
\definecolor{webbrown}{rgb}{.6,0,0}

\usepackage{color}
\usepackage{fullpage}
\usepackage{float}

\usepackage{graphics}
\usepackage{latexsym}
\usepackage{epsf}
\usepackage{breakurl}

\usepackage[margin=1in]{geometry} 
\usepackage{tikz}
\usetikzlibrary {arrows.meta}

\newcommand{\Z}{{\mathbb Z}}

\newcommand{\R}{{\mathbb R}}

\newcommand{\sbar}{\,\;\vert\,\;}

\newcommand{\ehr}{\text{\rm Ehr}}
\newcommand{\seqnum}[1]{\href{https://oeis.org/#1}{\rm \underline{#1}}}

\begin{document}

\theoremstyle{plain}
\newtheorem{theorem}{Theorem}
\newtheorem{corollary}[theorem]{Corollary}
\newtheorem{lemma}[theorem]{Lemma}
\newtheorem{proposition}[theorem]{Proposition}

\theoremstyle{definition}
\newtheorem{definition}[theorem]{Definition}
\newtheorem{example}[theorem]{Example}
\newtheorem{conjecture}[theorem]{Conjecture}
\newtheorem{observation}[theorem]{Observation}
\newtheorem{question}[theorem]{Question}

\theoremstyle{remark}
\newtheorem{remark}[theorem]{Remark}

\begin{center}
\vskip 1cm{\LARGE\bf Proofs of the conjectures about the\\
\vskip .1in
number of pairs of nondecreasing sequences\\
\vskip .1in
subject to equality-of-zero-multiplicity\\
\vskip .1in
and equality-of-sum constraints\\
}
\vskip 1 cm
\large
Yasuhiko Kamiyama\\
Department of Mathematical Sciences \\
Faculty of Science\\
University of the Ryukyus \\
Nishihara-Cho, Okinawa 903-0213 \\
Japan\\
\href{mailto:yasuhikokamiyama@outlook.jp}{\tt yasuhikokamiyama@outlook.jp} 
\end{center}

\vskip .2 in

\begin{abstract}
For positive integers $n$ and $k$, we define the nonnegative integer
$T(n,k)$ as follows: Let $S(n,k)$ be the set of pairs of nondecreasing
sequences of $n$ integers---with each integer taking a value from $0$ to 
$k$---such that both sequences in a pair
contain the same number of zeros and
have the same total sum. We define $T(n,k)$ to be the cardinality
of $S(n,k)$. 
In $2011$, Hardin posted the OEIS entries 
\seqnum{A203286}--\seqnum{A203297}.
They include conjectures
about the recurrence relations for the sequences
 $(T(1,k), T(2,k), \dots)$ (where $k$ is fixed at $7$ or less) 
and those for the sequences
$(T(n,1), T(n,2),\dots)$ (where $n$ is fixed at $7$ or less). 
The purpose of this paper is to prove that all Hardin's conjectures 
are true. For this purpose, we make effective use of Ehrhart theory.
\end{abstract}

\section{Introduction}
\subsection{The integer sequence $T(n,k)$}\label{11}
We begin by recalling the integer sequence $T(n,k)$ from the entry \seqnum{A203291} in the OEIS (\cite{SL}).

\begin{definition}\label{ap30a}
For positive integers $n$ and $k$, we set
\begin{equation*}
S(n,k):=\{((a_1,\dots,a_n),(b_1,\dots,b_n))\in \Z^n \times \Z^n \sbar\text{(i), (ii) and (iii) hold}\}.
\end{equation*}
Here
\begin{enumerate}
\item[(i)] $
0 \leq a_1\leq \dots \leq a_n \leq k 
\quad \text{and}\quad 
0 \leq b_1 \leq \dots \leq b_n \leq k.$

\item[(ii)] $|\{ i \in \{1,\dots, n\} \sbar a_i=0 \}|=|\{i\in \{1,\dots,n \} \sbar
b_i=0\}|,$
where $|\;|$ denotes the cardinality.

\item[(iii)]
$\displaystyle{\sum_{i=1}^n a_i=\sum_{i=1}^n b_i.}$
\end{enumerate}

We set $T(n,k):= |S(n,k)|$. 
\end{definition}

The purpose of this paper is to investigate the properties of
$T(n,k)$ in detail.

\subsection{The key highlight of this paper}
We will explain in detail the significance of the sequence $T(n,k)$ in Subsection
\ref{signi},
the current research status of $T(n,k)$ 
in Subsection \ref{current}, and the purpose of this paper in Subsection
\ref{pur}. 
Here we explain the key highlight of this paper.

$\bullet$ In $2011$, Hardin made conjectures on 
the recurrence relations for the sequences
 $(T(1,k),
\newline
 T(2,k), \dots)$ (where $k$ is fixed at $7$ or less) 
and those for the sequences
$(T(n,1), T(n,2),\dots)$ (where $n$ is fixed at $7$ or less).

$\bullet$ In this paper, we prove all these conjectures to be true. 

$\bullet$ In the course of the proof, we show that these recurrence
relations are closely related to the denominators of the Ehrhart
series of the polytopes $P(n)$. Here the Ehrhart series of a polytope
is in general a rational function.

\subsection{The original definition of $T(n,k)$}
To be precise, the definition of $T(n,k)$ in Definition \ref{ap30a} is slightly different 
from the one in \seqnum{A203291}.
Since the definition in Definition \ref{ap30a} is easier to use, we use it
for the rest of this paper. Just to be sure, we verify that the original
definition and the definition in Definition \ref{ap30a} are the same.

For positive integers $n$ and $k$, we set
\begin{equation*}
U(n,k):=\{(\alpha_1,\alpha_2,\dots,\alpha_{2n})\in \Z^{2n}\sbar\text{(i), (ii) and (iii) hold}\}.
\end{equation*}
Here
\begin{enumerate}
\item[(i)] 
$\displaystyle{-k\leq \alpha_1\leq \alpha_2\leq \dots \leq \alpha_{2n}\leq k}$.
\item[(ii)]
$\displaystyle{|\{i \in \{1,\dots,2n\} \sbar \alpha_i< 0\}|=
|\{i \in \{1,\dots,2n\} \sbar \alpha_i> 0\}|}$.
\item[(iii)] 
$\displaystyle{\sum_{i=1}^{2n}\alpha_i=0}$.
\end{enumerate}
We set $V(n,k):=|U (n,k)|$. The sequence $V(n,k)$ is the
original definition in \seqnum{A203291}.
The following lemma holds. 

\begin{lemma}\label{28gh}
(i) There is a bijection between $S(n,k)$ and $U (n,k)$.

(ii) We have $T(n,k)=V(n,k)$. 
\end{lemma}

\begin{proof}
(i) We define the map $f:S(n,k) \to U (n,k)$ by
\begin{align*}
f((a_1,a_2, \dots,&a_{n-1},a_n),(b_1,b_2,\dots,b_{n-1},b_n))\\
&=\,
(-a_n,-a_{n-1},\dots,-a_2,-a_1,b_1,b_2,\dots,b_{n-1},b_n).
\end{align*}
Then $f$ is indeed a bijection to $U(n,k)$.

(ii) The item is clear from item (i).
\end{proof}

\subsection{A combinatorial problem}
We give a combinatorial
problem which produces $T(n,k)$: 
We fix positive integers $n$ and $k$. Assume that for each $i$
(where $0\leq i \leq k$), there are infinitely many balls numbered $i$.
Assume also that there are boxes $A$ and $B$. We put $n$ balls into $A$,
and we put $n$ balls into $B$. Here we assume the following conditions:

$\bullet$ The numbers on the balls in $A$ may be duplicate. 
Similarly, those in $B$ may be duplicate.

$\bullet$ The number of the balls numbered $0$ in $A$ is the same as 
that in $B$.

$\bullet$ The sum of the numbers on the balls in $A$ is the same as 
that in $B$.

Then $T(n,k)$ in Definition \ref{ap30a} 
is equal to the total number of ways of
putting balls into $A$ and $B$.

\subsection{The significance of the sequence $T(n,k)$}\label{signi}
When the author submitted \cite{K} for publication, the reviewer 
provided the following comments:
Understanding the behaviors of $T(n,k)$
is of broader mathematical interest, as these partition structures
connect directly to applications in Gr\"obner bases, conditional statistical sampling, and integer programming. 

The background to these comments appear to be as follows: 
In \cite{D}, in order to
study integer partition problems, a sequence $W(n,k)$, which is similar
to $T(n,k)$, was defined. 
And the following three applications of $W(n,k)$ were
given: Firstly, an application to Gr\"obner basis was considered. The results were generalized and published in \cite{S}.

Secondly, an application to statistics was considered. The results were
generalized and published in \cite{D1}.

Thirdly, an application to integer programming problems was considered.
According to the authors of \cite{D}, 
the research background is 
\cite[Subsection 17.3]{SC}.

\subsection{The current research status of $T(n,k)$}\label{current}
The current research status of $T(n,k)$ is given in the following Table
\ref{table1}.

\begin{table}[H]
\caption{The contents of the OEIS entries 
\seqnum{A203286}--\seqnum{A203297}}
\begin{center}
\begin{tabular}{cccccc}
\toprule
\textbf{Entry Number} & \textbf{$T(n,k)$}
 & \textbf{R.R.} & \textbf{G.F.} & \textbf{G.T.} &\textbf{Resolution}
 \\  \midrule
\seqnum{A203286} & $T(n,3)$ & Yes & Yes & Yes & Yes
 \\ \bottomrule
\seqnum{A203287} & $T(n,4)$ & Yes & Yes & No & No\\ \midrule
\seqnum{A203288} & $T(n,5)$ & Yes & No & No & No\\ \midrule
\seqnum{A203289} & $T(n,6)$ & Yes & No & No & No\\ \midrule
\seqnum{A203290} & $T(n,7)$ & Yes & No & No & No\\ \midrule
\seqnum{A203291} & Definition of $T(n,k)$  & N/A & N/A & N/A
& N/A\\ \midrule
\seqnum{A203292} & $T(2,k)$ & Yes & Yes & Yes & Yes\\ \midrule
\seqnum{A203293} & $T(3,k)$ & Yes & Yes & No & No\\ \midrule
\seqnum{A203294} & $T(4,k)$ & Yes & No & No & No\\ \midrule
\seqnum{A203295} & $T(5,k)$ & Yes & No & No & No\\ \midrule
\seqnum{A203296} & $T(6,k)$ & Yes & No & No & No\\ \midrule
\seqnum{A203297} & $T(7,k)$ & Yes & No & No & No\\ \bottomrule
\end{tabular}
\end{center}
\label{table1}
\end{table}

About Table \ref{table1}, we give the following remarks.

(i) (a)
R.R., G.F. and G.T. stand for
recurrence relation, generating function and 
general term, respectively.

\quad \, (b) \lq\lq Yes" (or \lq\lq No") in Table \ref{table1} 
indicates whether the corresponding conjecture is
included (or not) in the OEIS entry.

(ii) Since the following formulas are elementary, 
they are not indexed in the OEIS:
\begin{equation}\label{three}
T(n,1)=n+1,\;\; T(n,2)={n+2 \choose 2} \quad \text{and} \quad (1,k)=k+1.
\end{equation}
\qquad\; (For the proof of \eqref{three}, 
see \cite[the proof of Example 1]{K}.)

(iii) The conjectures about R.R. and G.F. were made
by Hardin in 2011.

(iv) (a) The conjectures about G.T. were made by Barker in 2018.

\quad \,\,\, (b)
The conjectures in (a) above were resolved in \cite{K}.

(v) The conjectures except in \seqnum{A203286} and
\seqnum{A203292} are stood unsolved.

\subsection{The purpose of this paper}\label{pur}
The purpose of this paper is twofold: 
Firstly, we define the generating functions by
$\Phi (k, z):= \sum_{n=1}^\infty T(n,k)z^n$ and 
$\Psi (n, z):= \sum_{k=1}^\infty T(n,k)z^k$. 
Then we prove formulas which represent $\Phi(k, z)$ and
$\Psi(n, z)$ (where $k$ and $n$ are arbitrary) in terms of the Ehrhart series of the polytopes $P(n)$. 

Secondly, using our formulas, we determine 
$\Phi (k, z)$ for $k\leq 8$ and $\Psi(n, z)$ for $n\leq 7$. 
These results show the following two items:

$\bullet$ If the generating function $f(z)$ of a sequence 
$\{\alpha(m)\}_{m\geq 1}$ 
is a rational
function, then we can read the recurrence relation for the sequence
from the denominator of $f(z)$. Using this fact, we prove that
all conjectures about the recurrence relations in Table \ref{table1} are true.

$\bullet$ $\Phi(8, z)$ is a new result that is not included 
in the OEIS.

\subsection{The difference between the methods in \cite{K} and this paper}
As stated in Subsection \ref{current}, the general terms for
$T(n,3)$ and $T(2,k)$ were determined in \cite{K}. The method
of proofs is
elementary. The main works are computations of binomial sums.
We do not need computer calculations.

On the other hand, in this paper, we determine all generating
functions in Table \ref{table1}. For this purpose, we relate
$\Phi (k, z)$ and $\Psi (n, z)$ in Subsection \ref{pur} to the Ehrhart
series of the polytopes $P(n)$. Thus, we need a major theory, 
such as Ehrhart theory. Usually, we need computer calculations
when we compute the
Ehrhart series of polytopes. (In this paper, we used the software
\cite{BI}.) This is the reason why the elementary method in \cite{K} cannot
be used to solve all conjectures about the recurrence relations in
Table \ref{table1}.

\subsection{The organization of this paper}
This paper is organized as follows. 
In Section 2 we recall Ehrhart theory.
In Section 3 we introduce the polytope $P(n)$, which plays a central role
in this paper.
In Section 4 we state our main results.
In Section 5 we prove two auxiliary lemmas, which are used in Section 6.
In Section 6 we prove our main results.

\subsection{Table of Notations}\label{1f}
The notations used in this paper are summarized in the following Table
\ref{table2}.

\begin{table}[H]
\caption{Table of notations.}
\begin{center}
\begin{tabular}{ccc}
\toprule
\textbf{Notation}
 & \textbf{Definition} & \textbf{Defined Place}\\  \midrule
 $S(n,k)$ & set of pairs of certain integer sequences & 
Definition \ref{ap30a}\\  \midrule
$|S|$ & cardinality of the set $S$ & Definition \ref{ap30a}\\
\midrule
$T(n,k)$ & $|S(n,k)|$ & 
Definition \ref{ap30a}\\  \midrule
$\mathcal{P}$ & polytope & Subsection \ref{21}\\  \midrule
$t \mathcal{P}$ & dilation of $\mathcal{P}$ by a factor $t$ &
Subsection \ref{22}\\ \midrule
$L_\mathcal{P} (t)$ & number of lattice points in $t \mathcal{P}$
& Subsection \ref{22}\\ \midrule
$\ehr_{\mathcal{P}}(z)$ & Ehrhart series of $\mathcal{P}$ &
Subsection \ref{22}\\ \midrule
$P(n)$ & polytope in $\R^n \times \R^n$ & Definition \ref{pn}\\ \midrule
$\text{N} (P(n), z)$ & numerator of $\ehr_{P(n)}(z)$
& Definition \ref{hj}\\ \midrule
$\text{D} (P(n), z)$ & denominator of $\ehr_{P(n)}(z)$
& Definition \ref{hj}\\ \midrule
$\Phi (k, z)$ & generating function $\sum_{n=1}^\infty T(n,k) z^n$ & Definition \ref{10y} \\ \midrule
$\Psi (n, z)$ & generating function $\sum_{k=1}^\infty T(n,k) z^k$ & Definition \ref{10y} \\ \midrule
$\text{N} (f(z))$ & numerator of the rational function $f(z)$ &
Definition \ref{14k}\\ \midrule
$\text{D} (f(z))$& denominator of the rational function $f(z)$ &
Definition \ref{14k}\\ \midrule
$Q(k)$ & polytope in $\R^k \times \R^k$ & Definition \ref{14a}\\ \midrule
$J(n,k,q)$ & subset of $S(n,k)$ & Subsection \ref{vv}
\\ \bottomrule
\end{tabular}
\end{center}
\label{table2}
\end{table}

\section{Ehrhart theory}\label{eh}
\subsection{Polytope}\label{21}
A {\it polytope} $\mathcal{P}$ is the convex hull of a finite collection
of points in the Euclidean space $\R^m$. Equivalently, a polytope
is a bounded intersection of finitely
many half-spaces. 

The dimension of a polytope $\mathcal{P}$ is the
dimension of the affine hull of $\mathcal{P}$. 
If $\mathcal{P}$ has dimension $d$, we call $\mathcal{P}$ a $d$-polytope.

A polytope $\mathcal{P}$ is called {\it rational} if all of its vertices
have rational coordinates.

\subsection{The Ehrhart series}\label{22}
Given a polytope $\mathcal{P}$ and a nonnegative integer $t$, let
$t \mathcal{P}$ be the dilation of $\mathcal{P}$ by a factor $t$, and
define the function $L_\mathcal{P}: \Z_{\geq 0}\to \Z_{\geq 0}$
by
\begin{equation}\label{LP}
L_{\mathcal{P}} (t)= | t \mathcal{P} \cap \Z^m|.
\end{equation}

We define the generating function of $L_{\mathcal{P}}$ by
\begin{equation}\label{1}
\ehr_{\mathcal{P}} (z):= \sum_{t=0}^\infty L_{\mathcal{P}}(t)z^t.
\end{equation}
This generating function is called the {\it Ehrhart series} of
$\mathcal{P}$. 

\subsection{Ehrhart's theorem for rational polytopes}
\begin{theorem}\label{ehr}
Let $\mathcal{P}$ be a rational $d$-polytope and let $p$ be the least
common multiple of the denominators of the coordinates of the vertices
of $\mathcal{P}$. Then
\begin{equation}\label{2}
\ehr_{\mathcal{P}} (z)= \frac{g(z)}{(1-z^p)^{d+1}},
\end{equation}
for some integer-coefficient polynomial $g(z)$ of degree less than $p(d+1)$.
\end{theorem}

Theorem \ref{ehr} was first proved in \cite{E}. A good reference is
\cite[p.\ 80]{B}.

\begin{remark}\label{9a}
The remarkable part of Theorem \ref{ehr} is as follows:
We can compute the right-hand side of \eqref{2} with the aid of a
computer. Below we explain the reason why computer calculation terminates 
in a finite number of steps.

(i) We compute the coordinates of the vertices of $\mathcal{P}$.
Then we can determine $p$. Hence we can determine the denominator of  
the right-hand side of \eqref{2}.

(ii) Clearing the denominator, we rewrite \eqref{2} as
\begin{equation}\label{po}
g(z)= \Bigl(1+L_{\mathcal{P}}(1)z+ \dots+L_{\mathcal{P}}(p(d+1)-1)
z^{p(d+1)-1}
+\dots\Bigr)
 \cdot \sum_{i=0}^{d+1} (-1)^i {d+1 \choose i}  z^{pi}.
\end{equation}
Since $\deg (g(z))<p(d+1)$, 
if we compute
$L_{\mathcal{P}}(t)$ for $1\leq t \leq p(d+1)-1$, 
then we can determine $g(z)$ from \eqref{po}. 

(iii) There are many good software to compute $\ehr_{\mathcal{P}}(z)$.
The author used \cite{BI} when computing the results in this paper.
\end{remark}

\begin{remark}\label{tri}
The numerator and denominator of the right-hand side of \eqref{2}
may have common factors. In this paper, we always reduce to lowest terms.
For example, let $\mathcal{P}$ be the triangle whose vertices are
$(0,0)$, $(1,0)$ and $\displaystyle{\Bigl(0,\frac{1}{2}\Bigr)}$. 
If we write exactly as the right-hand side of \eqref{2}, then
$\displaystyle{\ehr_{\mathcal{P}}(z)= \frac{z^2+2z+1}{(1-z^2)^3}}$.
But in this paper, we write it as 
\,$\displaystyle{\frac{1}{(1-z)^3(1+z)}}$.
\end{remark}

\section{The polytope $P(n)$}
\subsection{Definition of $P(n)$} \label{31}
The following polytope $P(n)$ plays a central role in this paper.
\begin{definition}\label{pn}
For $n \geq 1$, we define the polytope $P(n)$ as follows:
\begin{equation*}
P(n):=
\{((x_1,\dots,x_n),(y_1,\dots,y_n)) \in \R^n \times \R^n
\sbar \text{(i) and (ii) hold}\}.
\end{equation*}
Here
\begin{enumerate}
\item[(i)] $0\leq x_1\leq \dots \leq x_n \leq 1$\; and \;$0\leq y_1 \leq
\dots \leq y_n \leq 1$.
\item[(ii)] $\displaystyle{\sum_{i=1}^n x_i= \sum_{i=1}^n y_i}$.
\end{enumerate}
\end{definition}

In the notation of Subsection \ref{21}, $P(n)$ is a $(2n-1)$-polytope. 

\subsection{$\ehr_{P(n)}(z)$ for $1\leq n \leq 7$}\label{32}
\begin{definition}\label{hj}
We denote by $\text{N}(P(n), z)$ and $\text{D} (P(n), z)$ the
numerator and denominator of $\ehr_{P(n)}(z)$ respectively,
where following Remark \ref{tri}, we reduce the fraction
$\ehr_{P(n)}(z)$ to lowest terms.
\end{definition}

\begin{proposition}\label{sat1}
Using the notations in Definition \ref{hj}, the following results
hold:

(i) $\text{\rm N} (P(1), z)=\; 1$\; and \; 
$\text{\rm D} (P(1), z)=\;(1-z)^2 .$

\vspace{2mm}
(ii) $\text{\rm N} (P(2), z)=\; 1+z^2$\; and \; 
$\text{\rm D} (P(2), z)=\;(1-z)^4 (1+z).$

\vspace{2mm}
(iii) $\text{\rm N} (P(3), z)=\; 1+z+5 z^2+8 z^3+5 z^4+z^5+z^6$

and \;\; $\text{\rm D} (P(3), z)=\;(1-z)^6 (1+z)^2
   \left(1+z+z^2\right).$

\vspace{2mm}
(iv) $\text{\rm N} (P(4), z)=\; 1+2 z+15 z^2+40 z^3+77 z^4+106
   z^5+122 z^6+106 z^7+77
   z^8+40 z^9+15 z^{10}+2
   z^{11}+z^{12}$

and \;\; $\text{\rm D} (P(4), z)=\;(1-z)^8 (1+z)^3
   \left(1+z^2\right)
   \left(1+z+z^2\right)^2.$

\vspace{2mm}
(v) $\text{\rm N}(P(5), z)=\; 1+3 z+30 z^2+124 z^3+366
   z^4+839 z^5+1592 z^6+2547
   z^7+3545 z^8+4285 z^9+4574
   z^{10}+4285 z^{11}+3545
   z^{12}+2547 z^{13}+1592
   z^{14}+839 z^{15}+366
   z^{16}+124 z^{17}+30
   z^{18}+3 z^{19}+z^{20}$

and \;\; $\text{\rm D} (P(5), z)=\;(1-z)^{10} (1+z)^4
   (1+z^2)^2
   (1+z+z^2)^2
   (1+z+z^2+z^3+z^4).$

\vspace{2mm}
(vi) $\text{\rm N} (P(6), z)=\; 1+4 z+52 z^2+294 z^3+1184
   z^4+3696 z^5+9572 z^6+21134
   z^7+41049 z^8+71084
   z^9+111393 z^{10}+159122
   z^{11}+208867 z^{12}+252744
   z^{13}+283174 z^{14}+293968
   z^{15}+283174 z^{16}+252744
   z^{17}+208867 z^{18}+159122
   z^{19}+111393 z^{20}+71084
   z^{21}+41049 z^{22}+21134
   z^{23}+9572 z^{24}+3696
   z^{25}+1184 z^{26}+294
   z^{27}+52 z^{28}+4
   z^{29}+z^{30}$

and \;\; $\text{\rm D}(P(6), z)=\;(1-z)^{12} (1+z)^5
   (1+z^2)^2
   (1-z+z^2)
   (1+z+z^2)^3
   (1+z+z^2+z^3+z^4)^2.$
   
\vspace{2mm}
(vii) $\text{\rm N} (P(7), z)=\; 1+5 z+81 z^2+599 z^3+3101
   z^4+12343 z^5+40340
   z^6+112259 z^7+274160
   z^8+598960 z^9+1189063
   z^{10}+2168637
   z^{11}+3666636
   z^{12}+5785007
   z^{13}+8564418
   z^{14}+11946203
   z^{15}+15754102
   z^{16}+19691963
   z^{17}+23378717
   z^{18}+26399958
   z^{19}+28386365
   z^{20}+29078736
   z^{21}+28386365
   z^{22}+26399958
   z^{23}+23378717
   z^{24}+19691963
   z^{25}+15754102
   z^{26}+11946203
   z^{27}+8564418
   z^{28}+5785007
   z^{29}+3666636
   z^{30}+2168637
   z^{31}+1189063
   z^{32}+598960 z^{33}+274160
   z^{34}+112259 z^{35}+40340
   z^{36}+12343 z^{37}+3101
   z^{38}+599 z^{39}+81
   z^{40}+5 z^{41}+z^{42}$

and \;\; $\text{\rm D}(P(7), z)=\;(1-z)^{14} (1+z)^6
   (1+z^2)^2
   (1-z+z^2)^2
   (1+z+z^2)^4
   (1+z+z^2+z^3+z^4
   )^2
   (1+z+z^2+z^3+z^4+z^5+z
   ^6).$
\end{proposition}

\begin{proof}
The proposition follows from computer calculations using \cite{BI}.
\end{proof}

\begin{remark}\label{1a}
By standard arguments in Ehrhart theory, the following results 
can be shown to hold for $n \geq 1$:

(i) The polynomial $\text{\rm N}(P(n), z)$ is palindromic 
of degree $n^2-n$. Equivalently, 
$$z^{n^2-n}\cdot \text{\rm N}\Bigl(P(n), \frac{1}{z}\Bigr)=\text{\rm N}(P(n),z).$$
Moreover, all coefficients of $\text{\rm N}(P(n), z)$ are positive integers. 

(ii) The polynomial $\text{\rm D}(P(n), z)$ is a product of cyclotomic
polynomials, the exponent of $1-z$ is $2n$, and its degree is 
$n^2+1$. In particular, $\text{\rm D}(P(n), z)$ is also palindromic.

One can verify that the computational results obtained in Proposition \ref{sat1} agree with the notes mentioned in (i) and (ii) above.
\end{remark}

\subsection{The consistency of $\ehr_{P(n)}(z)$ for small $n$ with the OEIS entries}\label{33}
In Subsection \ref{32} we have computed $\ehr_{P(n)}(z)$ for 
$1\leq n\leq 7$.
For our reference, we verify that $\ehr_{P(1)}(z)$ is straightforward, 
and that
$\ehr_{P(n)}(z)$ for $n=2$ or $3$ is
already documented in the OEIS. 
We set 
\begin{equation}\label{yy}
X(n, z):= \sum_{t=1}^\infty
L_{P(n)}(t-1) z^t.
\end{equation}
Here $L_{\mathcal{P}}(t)$ is defined in \eqref{LP}.
It is clear that
\begin{equation}\label{21b}
X(n, z)= z\cdot \ehr_{P(n)}(z).
\end{equation}

We show that the known results on $X(n, z)$ (where $n=1,2$ or $3$) 
and Proposition \ref{sat1} are consistent via \eqref{21b}.

$\bullet$ {\it The case for $n=1$.} Since $L_{P(1)}(t-1)=t$, we have 
from \eqref{yy} that 
$\displaystyle{X(1, z)=\frac{z}{(1-z)^2}}.$ By \eqref{21b},
this agrees with Proposition \ref{sat1} (i).

\smallskip
$\bullet$ {\it The case for $n=2$.} The function $z \cdot \ehr_{P(2)}(z)$
(where $\ehr_{P(2)}(z)$ is given in Proposition \ref{sat1} (ii))
appears in \seqnum{A131941}. To be precise, the entry \seqnum{A131941} 
is the page about the generating function for
another integer sequence, but that page does not contain the description about $X(2, z)$. 
But by direct computations regarding $L_{P(2)}(t-1)$, one can verify
that $X(2, z)$ is equal to $z \cdot \ehr_{P(2)}(z)$. 
(When computing, one can modify the proof of \cite[Theorem 1]{K}.)

\smallskip
$\bullet$ {\it The case for $n=3$.} The OEIS entry \seqnum{A071009} is exactly
the page for $X(3, z)$. From the page, one can verify that 
$X(n,3)$ is equal to
$z\cdot \ehr_{P(3)}(z)$, where $\ehr_{P(3)}(z)$ is given in
Proposition \ref{sat1} (iii). 

\section{Main results}
\subsection{Definitions of $\Phi(k, z)$ and $\Psi(n, z)$}\label{21aa}
\begin{definition}\label{10y}
(i) For a fixed $k$, we define the generating function as follows:
\begin{equation*}\label{Phi}
\Phi (k, z):=\sum_{n=1}^\infty T(n,k) z^n.
\end{equation*}
(ii) For a fixed $n$, we define the generating function as follows:
\begin{equation*}\label{Psi}
\Psi (n, z):=\sum_{k=1}^\infty T(n,k) z^k.
\end{equation*}
\end{definition}

\subsection{The main results on $\Phi(k, z)$}\label{21bb}
\begin{theorem}\label{main1}
(i) We have the following results:
\begin{align}
\Phi (1,z)=&\; \frac{2z-z^2}{(1-z)^2}\quad \text{and}\label{28a}\\
\Phi (k, z)=&\; \frac{\ehr_{P(k-1)}(z)}{1-z}-1 \quad \text{for $k\geq 2$}.
\label{10h}
\end{align}

(ii) In particular, $\Phi (k, z)$ is a rational function for all
$k\geq 1$. 
\end{theorem}

\begin{remark}\label{25jjk}
(i) Theorem \ref{main1} is not a recurrence relation. Since we have
not defined $P(0)$, we wrote $\Phi(1,z)$ separately. 
If interpret $P(0)=\{0\}$, \eqref{10h} also holds for $k=1$.

(ii) The reason for the term $-1$ in \eqref{10h} is as follows: Since 
$T(n,k)$ is defined for positive integers $n$ and $k$, we forget
the constant term which corresponds to $T(0,k)$.
\end{remark}

\subsection{The main results on $\Psi(n, z)$}\label{21cc}
\begin{theorem}\label{main2}
(i) We have the following recurrence relation:
\begin{align}
\Psi (1, z)=&\; \frac{2z-z^2}{(1-z)^2} \quad \text{and}\label{28b}\\
\Psi (n, z)=&\;\Psi (n-1, z)+ z\cdot \ehr_{P(n)}(z)\quad \text{for $n\geq 2$}.\label{10hk}
\end{align}

(ii) In particular, $\Psi (n, z)$ is a rational function for all
$n\geq 1$. 
\end{theorem}

\subsection{The results concerning $\Phi (k, z)$ for $k\leq 8$ and $\Psi(n, z)$ for $n\leq 7$}\label{21dd}
\begin{definition}\label{14k}
Hereafter, we use the following notations:
Let $\displaystyle{f(z) = \frac{p(z)}{q(z)}}$ be a rational function. 
Then we
write the numerator $p(z)$ by $\text{N}(f(z))$ and the denominator
$q(z)$ by $\text{D}(f(z))$.
\end{definition}

\begin{theorem}\label{ex1}
In Definition \ref{14k}, we set $f(z):=\Phi(k, z)$. 
Then the following results hold:

(i) $\text{\rm N} (\Phi(1, z))=\; 2z-z^2$ \;\; and \;\; 
$\text{\rm D} (\Phi (1, z))=\;(1-z)^2.$

(ii) $\text{\rm N} (\Phi(2, z))=\; 3z-3z^2+z^3$\;\;
and \;\; 
$\text{\rm D} (\Phi (2, z))=\;(1-z)^3.$

(iii) $\text{\rm N} (\Phi(3, z))=\; 4 z-4 z^2+5 z^4-4 z^5+z^6$

and \;\; 
$\text{\rm D} (\Phi (3, z))=\;(1-z)^5 (1+z).$

\vspace{2mm}
(iv) $\text{\rm N} (\Phi(4, z))=\; 5 z+z^2+5 z^3+11 z^4+z^5+z^6-6
   z^7+3 z^8+4 z^9-4
   z^{10}+z^{11}$

and \;\; $\text{\rm D} (\Phi(4, z))=\;(1-z)^7 (1+z)^2
   \left(1+z+z^2\right).$

\vspace{2mm}
(v) $\text{\rm N} (\Phi(5, z))=\; 6 z+11 z^2+38 z^3+80 z^4+106
   z^5+129 z^6+96 z^7+78
   z^8+40 z^9+14 z^{10}+12
   z^{11}-6 z^{12}-3 z^{14}+2
   z^{15}+4 z^{16}-4
   z^{17}+z^{18}$

and \;\; $\text{\rm D} (\Phi(5, z))=\;(1-z)^9 (1+z)^3
   \left(1+z^2\right)
   \left(1+z+z^2\right)^2.$

\vspace{2mm}
(vi) $\text{\rm N}(\Phi(6, z))=\; 7 z+26 z^2+122 z^3+370 z^4+836
   z^5+1599 z^6+2543 z^7+3545
   z^8+4281 z^9+4570
   z^{10}+4294 z^{11}+3545
   z^{12}+2549 z^{13}+1590
   z^{14}+839 z^{15}+357
   z^{16}+128 z^{17}+34
   z^{18}+3 z^{19}+5 z^{20}-7
   z^{21}+3 z^{22}-4 z^{23}+2
   z^{24}+4 z^{25}-4
   z^{26}+z^{27}$

and \;\; $\text{\rm D} (\Phi(6, z))=\;(1-z)^{11} (1+z)^4
   (1+z^2)^2
   (1+z+z^2)^2
   (1+z+z^2+z^3+z^4 ).$

\vspace{2mm}
(vii) $\text{\rm N} (\Phi(7, z))=\; 8 z+48 z^2+292 z^3+1188
   z^4+3694 z^5+9576 z^6+21130
   z^7+41055 z^8+71078
   z^9+111388 z^{10}+159126
   z^{11}+208868 z^{12}+252746
   z^{13}+283174 z^{14}+293980
   z^{15}+283157 z^{16}+252746
   z^{17}+208865 z^{18}+159122
   z^{19}+111395 z^{20}+71082
   z^{21}+41066 z^{22}+21122
   z^{23}+9572 z^{24}+3694
   z^{25}+1183 z^{26}+290
   z^{27}+57 z^{28}+10
   z^{29}-5 z^{30}+4 z^{31}-4
   z^{32}+2 z^{33}-4 z^{34}+2
   z^{35}+4 z^{36}-4
   z^{37}+z^{38}$

and \;\; $\text{\rm D}(\Phi(7, z))=\;(1-z)^{13} (1+z)^5
   (1+z^2)^2
   (1-z+z^2)
   (1+z+z^2)^3
   (1+z+z^2+z^3+z^4)^2.$
   
\vspace{2mm}
(viii) $\text{\rm N} (\Phi(8, z))=\; 9 z+77 z^2+597 z^3+3105
   z^4+12341 z^5+40345
   z^6+112252 z^7+274166
   z^8+598960 z^9+1189056
   z^{10}+2168639
   z^{11}+3666635
   z^{12}+5785008
   z^{13}+8564420
   z^{14}+11946211
   z^{15}+15754094
   z^{16}+19691970
   z^{17}+23378708
   z^{18}+26399959
   z^{19}+28386361
   z^{20}+29078728
   z^{21}+28386381
   z^{22}+26399956
   z^{23}+23378721
   z^{24}+19691964
   z^{25}+15754101
   z^{26}+11946199
   z^{27}+8564420
   z^{28}+5784991
   z^{29}+3666644
   z^{30}+2168641
   z^{31}+1189062
   z^{32}+598969 z^{33}+274153
   z^{34}+112267 z^{35}+40332
   z^{36}+12341 z^{37}+3100
   z^{38}+600 z^{39}+79
   z^{40}+12 z^{41}+z^{42}-6
   z^{43}+7 z^{44}-5 z^{45}+2
   z^{46}-4 z^{47}+2 z^{48}+4
   z^{49}-4 z^{50}+z^{51}$  
   
and \;\; $\text{\rm D}(\Phi(8, z))=\;(1-z)^{15} (1+z)^6
   (1+z^2)^2
   (1-z+z^2)^2
   (1+z+z^2)^4
   (1+z+z^2+z^3+z^4
   )^2
   (1+z+z^2+z^3+z^4+z^5+z
   ^6).$
\end{theorem}

\begin{theorem}\label{ex2}
In Definition \ref{14k}, we set $f(z):=\Psi(n, z)$. 
Then the following results hold:

(i) $\text{\rm N} (\Psi(1, z))=\; 2z-z^2$

and \;\; 
$\text{\rm D} (\Psi (1, z))=\;(1-z)^2.$

(ii) $\text{\rm N} (\Psi(2, z))=\; 3 z-3 z^2+3 z^4-z^5$

and \;\; 
$\text{\rm D} (\Psi (2, z))=\;(1-z)^4 (1+z).$

\vspace{2mm}
(iii) $\text{\rm N} (\Psi(3, z))=\; 4 z-2 z^2+2 z^3+11 z^4+7
   z^5+z^6-4 z^7+z^8+3
   z^9-z^{10}$

and \;\; 
$\text{\rm D} (\Psi (3, z))=\;(1-z)^6 (1+z)^2
   \left(1+z+z^2\right).$

\vspace{2mm}
(iv) $\text{\rm N} (\Psi(4, z))=\; 5 z+17 z^3+47 z^4+82 z^5+107
   z^6+105 z^7+93 z^8+70
   z^9+44 z^{10}+29 z^{11}+5
   z^{12}-3 z^{14}+z^{15}+3
   z^{16}-z^{17}$

and \;\; $\text{\rm D} (\Psi(4, z))=\;(1-z)^8 (1+z)^3
   \left(1+z^2\right)
   \left(1+z+z^2\right)^2.$

\vspace{2mm}
(v) $\text{\rm N} (\Psi(5, z))=\; 6 z+3 z^2+47 z^3+171 z^4+443
   z^5+941 z^6+1680 z^7+2576
   z^8+3486 z^9+4145
   z^{10}+4391 z^{11}+4109
   z^{12}+3429 z^{13}+2512
   z^{14}+1627 z^{15}+913
   z^{16}+453 z^{17}+197
   z^{18}+76 z^{19}+28
   z^{20}+4 z^{21}+z^{22}-3
   z^{23}+z^{24}+3
   z^{25}-z^{26}$

and \;\; $\text{\rm D} (\Psi(5, z))=\;(1-z)^{10} (1+z)^4
   (1+z^2)^2
   (1+z+z^2)^2
   (1+z+z^2+z^3+z^4
   ).$

\vspace{2mm}
(vi) $\text{\rm N}(\Psi(6, z))=\; 7 z+7 z^2+99 z^3+465 z^4+1627
   z^5+4631 z^6+11243
   z^7+23660 z^8+44317
   z^9+74615 z^{10}+114400
   z^{11}+160616 z^{12}+208043
   z^{13}+249241 z^{14}+277341
   z^{15}+286788 z^{16}+276068
   z^{17}+247083 z^{18}+205578
   z^{19}+158497 z^{20}+113002
   z^{21}+74110 z^{22}+44505
   z^{23}+24291 z^{24}+11983
   z^{25}+5290 z^{26}+2092
   z^{27}+749 z^{28}+251
   z^{29}+76 z^{30}+27
   z^{31}+5 z^{32}+z^{33}-3
   z^{34}+z^{35}+3
   z^{36}-z^{37}$

and \;\; $\text{\rm D} (\Psi(6, z))=\;(1-z)^{12} (1+z)^5
   (1+z^2)^2
   (1-z+z^2)
   (1+z+z^2)^3
   (1+z+z^2+z^3+z^4
   )^2.$

\vspace{2mm}
(vii) $\text{\rm N} (\Psi(7, z))=\; 8 z+12 z^2+180 z^3+1064
   z^4+4728 z^5+16974
   z^6+51576 z^7+135905
   z^8+318371 z^9+673011
   z^{10}+1301371
   z^{11}+2322995
   z^{12}+3858805
   z^{13}+5999352
   z^{14}+8773789
   z^{15}+12114158
   z^{16}+15841620
   z^{17}+19665657
   z^{18}+23220267
   z^{19}+26112414
   z^{20}+27996445
   z^{21}+28633034
   z^{22}+27942629
   z^{23}+26015498
   z^{24}+23098655
   z^{25}+19541221
   z^{26}+15733936
   z^{27}+12037181
   z^{28}+8732842
   z^{29}+5992355
   z^{30}+3877472
   z^{31}+2356947
   z^{32}+1340179
   z^{33}+709118 z^{34}+347271
   z^{35}+156440 z^{36}+64527
   z^{37}+24294 z^{38}+8385
   z^{39}+2693 z^{40}+832
   z^{41}+252 z^{42}+75
   z^{43}+28 z^{44}+5
   z^{45}+z^{46}-3
   z^{47}+z^{48}+3
   z^{49}-z^{50}$

and \;\; $\text{\rm D}(\Psi(7, z))=\;(1-z)^{14} (1+z)^6
   (1+z^2)^2
   (1-z+z^2)^2
   (1+z+z^2)^4
   (1+z+z^2+z^3+z^4
   )^2
   (1+z+z^2+z^3+z^4+z^5+z
   ^6).$
\end{theorem}

\begin{remark}\label{1b}
Combining Remark \ref{1a}, and Theorems \ref{main1} and \ref{main2},
the following results hold for $n\geq 1$ and $k \geq 1$:
\begin{align*}
&\deg(\text{\rm N} (\Phi(k, z)))=\deg(\text{\rm D} (\Phi(k, z))
=k^2-2k+3 \quad \text{and}\\
&\deg(\text{\rm N} (\Psi(n, z)))=\deg(\text{\rm D} (\Psi(n, z)))=n^2+1.
\end{align*}
\end{remark}

\subsection{Truth of Hardin's conjectures}\label{21ee}
\begin{corollary}\label{cor1}
(i) About Table \ref{table1}, all conjectures about the recurrence relations in the OEIS entries \seqnum{A203286}--\seqnum{A203290} and \seqnum{A203292}--\seqnum{A203297} are true.
The conjectures about the generating functions given in the entries
\seqnum{A203286}, \seqnum{A203287}, \seqnum{A203292} and 
\seqnum{A203293} are also true.

(ii) The function $\Phi (8, z)$ in Theorem \ref{ex1} (viii) is a new
result that is not included in the OEIS. We can read the recurrence relation
for $T(n,8)$ from $\text{\rm D}(\Phi(8, z))$.
\end{corollary}

\section{Auxiliary lemmas}
In this section we prove two independent lemmas.
\subsection{The first lemma}\label{fs}
\begin{definition}\label{14a}
For $k \geq 2$, we define the polytope $Q(k)$ as follows:
\begin{equation*}
Q(k):=
\{((u_1,\dots,u_k),(v_1,\dots,v_k)) \in \R^{k} \times \R^{k}
\sbar \text{(i), (ii) and (iii) hold}\}.
\end{equation*}
Here
\begin{enumerate}
\item[(i)] $0\leq u_i$\; and \;$0\leq v_i$ \; for $1\leq i \leq k$.
\item[(ii)] $\displaystyle{\sum_{i=1}^{k} u_i=1}$ \;and \;
$\displaystyle{\sum_{i=1}^{k} v_i=1}$.
\item[(iii)] $\displaystyle{\sum_{i=1}^{k} i \cdot u_i=\sum_{i=1}^{k} 
i\cdot v_i}$.
\end{enumerate}
\end{definition}

In the notation of Subsection \ref{21}, $Q(k)$ is a $(2k-3)$-polytope. 
Recall that the polytope $P(n)$ is defined in Definition \ref{pn}.
It is not difficult to prove the fact that
\begin{equation*}\label{p2}
\ehr_{P(1)}(z)=\ehr_{Q(2)}(z)=\frac{1}{(1-z)^2}.
\end{equation*}
Generalizing this, the following lemma holds true: 
\begin{lemma}\label{11s}
For all $n\geq 1$, we have
$$\ehr_{P(n)}(z)=\ehr_{Q(n+1)}(z).$$
\end{lemma}

\begin{proof}
Let $t$ be a nonnegative integer. We construct
the bijection $f: t Q(n+1)  \cap \Z^{2(n+1)}
 \to t P(n)  \cap \Z^{2n}$. Since constructions are
similar for all $n$, in order to simplify notations, we consider the
case $n=3$. We set
\begin{align*}
f((u_1,\dots,&u_4),(v_1,\dots,v_4))\\
&=((u_1,u_1+u_2,u_1+u_2+u_3),
(v_1,v_1+v_2,v_1+v_2+v_3)).
\end{align*}
We verify that $f$ is indeed a map to 
$ t P(3)  \cap \Z^{6}$. To do this, we need to prove
the following three equations: 
\begin{align}
&0\leq u_1\leq u_1+u_2\leq u_1+u_2+u_3 \leq t,\label{17j}\\
&0\leq v_1\leq v_1+v_2\leq v_1+v_2+v_3 \leq t\label{17k}
\quad \text{and} \\
&u_1+(u_1+u_2)+(u_1+u_2+u_3)=v_1+(v_1+v_2)+(v_1+v_2+v_3).\label{17m}
\end{align}

From the definition of $t Q(4) \cap \Z^8$, we have
\begin{align}
&0\leq u_i, \;\; 0\leq v_i \quad \text{for $1\leq i \leq 4$}, \label{17u}\\
&u_1+\dots+u_4=t,\;\; v_1+\dots+v_4=t \quad \text{and} \label{17v}\\
&\sum_{i=1}^4 i \cdot u_i=
\sum_{i=1}^4 i \cdot v_i.\label{17w}
\end{align}

Firstly, \eqref{17j} and \eqref{17k} follow from \eqref{17u} and \eqref{17v}.

Secondly, we prove \eqref{17m}. Note that \eqref{17m}
is equivalent to
\begin{equation}\label{we}
3u_1+2u_2+u_3=3v_1+2v_2+v_3.
\end{equation}
From \eqref{17v}, we have
\begin{equation}\label{13rr}
4 (u_1+\dots+u_4)=4 (v_1+\dots+v_4).
\end{equation}
Subtracting \eqref{17w} from \eqref{13rr}, 
we obtain \eqref{we}. 
This completes the proof that 
$f$ is indeed a map to $ t P(3)  \cap \Z^{6}$. 

The map $f$ is a bijection. In fact, the inverse mapping $g$ is constructed
as follows:
\begin{align*}
g(&(x_1,x_2,x_3),(y_1,y_2,y_3))\\
&=((x_1,x_2-x_1,x_3-x_2,t-x_3),
(y_1,y_2-y_1,y_3-y_2,t-y_3)).
\pushQED{\qed}
\qedhere
\end{align*}
\end{proof}

\subsection{The second lemma}\label{sl}
The following lemma is well-known in discrete mathematics and is 
used in the proof of Corollary \ref{cor1}. 

\begin{lemma}\label{sunfg}
Let $\{\alpha(m)\}_{m\geq 1}$ be a sequence and let
$\displaystyle{f(z):= \sum_{m=1}^\infty \alpha(m)z^m}$ be the generating function. We assume the following conditions:

$\bullet$ We assume that $f(z)$ is a rational function
and write $\displaystyle{f(z)=\frac{p(z)}{q(z)}}$. 

$\bullet$ We assume that $q(z)$ has the following form:  
$\displaystyle{q(z)=1+\sum_{i=1}^{d} \beta_i z^i}$. 

Then the following recurrence relation holds:
$$\alpha(m)=-\sum_{i=1}^{d} \beta_{i}\cdot \alpha(m-i) \quad \text{for
$m>\deg (p(z))$.}$$
\end{lemma}

\begin{proof}
Writing $f(z) q(z)=p(z)$ in power series, we have
\begin{equation}\label{19a}
(\alpha(1)z+\alpha(2)z^2+\dots+\alpha(m)z^m+\dots)(1+\beta_1 z+\dots+
\beta_d z^d)=p(z).
\end{equation}

$\bullet$ The coefficient of $z^m$ in the left-hand side of \eqref{19a} is
\begin{equation*}\label{sunbv}
\alpha(m)+\alpha(m-1)\cdot \beta_1+\dots+\alpha(m-d)\cdot \beta_d.
\end{equation*}

$\bullet$ On the other hand, if $m>\deg (p(z))$, then the coefficient of $z^m$
in the right-hand side of \eqref{19a} is $0$.

Comparing these items, the lemma follows.
\end{proof}

\section{Proofs of the main results}
\subsection{The difference in proof methods between \eqref{10h} and \eqref{10hk}}\label{vv}
For $0\leq q \leq n$, we set
\begin{equation*}
J(n,k,q):=
\{((a_1,\dots,a_n),(b_1,\dots,b_n))\in S(n,k) \sbar
|\{ i \in \{1,\dots, n\} \sbar a_i=0 \}|=q\}.
\end{equation*}
Note that by Definition \ref{ap30a} (ii), the following holds: 
\begin{equation}\label{2vv}
|\{ i \in \{1,\dots, n\} \sbar a_i=0 \}|=q \Leftrightarrow
|\{ i \in \{1,\dots, n\} \sbar b_i=0 \}|=q.
\end{equation}
Moreover, we have
\begin{equation}\label{12b}
S(n,k)=\underset{q=0}{\overset{n}{\coprod}} \;J(n,k,q)
\end{equation}

(i) The outline of the proof of \eqref{10h} is as follows.
By Lemma \ref{11s}, \eqref{10h} is equivalent to
the assertion that
\begin{equation}\label{14ee}
\Phi (k, z)= \frac{\ehr_{Q(k)}(z)}{1-z}-1.
\end{equation}
In order to prove \eqref{14ee}, 
we use the decomposition \eqref{12b} as it is.
We will prove that there is a bijection 
\begin{equation}\label{x1}
J(n,k,q)= (n-q)Q(k)  \cap \Z^{2k}.
\end{equation}
Combining \eqref{12b} and \eqref{x1}, we have
\begin{equation}\label{14as}
T(n,k)=\sum_{q=0}^n |J(n,k,q)|= \sum_{q=0}^n L_{Q(k)}(n-q).
\end{equation}
Here $L_{\mathcal{P}}(t)$ is defined in \eqref{LP}. 
The summation in the right end of \eqref{14as} is the reason why
we multiply $\displaystyle{\frac{1}{1-z}}$ to $\ehr_{Q(k)}(z)$ in
\eqref{14ee}. 

(ii) The outline of the proof of \eqref{10hk} is as follows.
In contrast to (i) above, we regard \eqref{12b} as
\begin{equation}\label{x2}
S(n,k)=\biggl(\;\underset{q=1}{\overset{n}{\coprod}} \;J(n,k,q)\;\biggr)
\coprod \,J(n,k,0).
\end{equation}
We will prove the following bijections:
\begin{align}
&\underset{q=1}{\overset{n}{\coprod}} \;J(n,k,q) = S(n-1,k)
\quad \text{and} \label{x3}\\
&J(n,k,0)=  (k-1)P(n) \cap \Z^{2n}. \label{x4} 
\end{align}
(The bijection \eqref{x4} is the important part. See
Remark \ref{18b} below.) 
Note that in \eqref{x4}, the left-hand side is \lq\lq$k$", whereas 
the right-hand side is \lq\lq$k-1$". This is the reason why we multiply
$z$ to $\ehr_{P(n)}(z)$ in \eqref{10hk}. 

\begin{remark}\label{18b}
We give a remark about the bijection in \eqref{x4}. Setting $q=0$
in \eqref{x1}, we, of course, obtain the bijection
\begin{equation}\label{18t}
J(n,k,0)= nQ(k)  \cap \Z^{2k}\end{equation}
But we want to compute $\Psi(n, z)$, which is by definition
the summation of
$T(n,k)z^k$ over $k$. In the definition of $\ehr_{\mathcal{P}}(z)$ 
in \eqref{1}, 
the fixed polytope $\mathcal{P}$ does not depend on $t$. 
By the same reason, in our case,
the polytope should not depend on $k$. Hence we should consider
$P(n)$ rather than $Q(k)$. 
This is the reason why we use \eqref{x4} rather than \eqref{18t}.
\end{remark}

\subsection{Proof of Theorem \ref{main1}}
\begin{proof}[Proof of \eqref{x1}]
For $1\leq i\leq k$, we set 
$$u_i:= |\{ j \in \{1,\dots, n\} \sbar a_j=i \}|\quad \text{and}\quad
v_i:= |\{ j \in \{1,\dots, n\} \sbar b_j=i \}|.$$
Then there is a bijection
\begin{equation}\label{mon2}
J(n,k,q)=\{((u_1,\dots,u_k),(v_1,\dots,v_k))\in 
\Z^k \times \Z^k\sbar 
\text{(i), (ii) and (iii) hold}\}.
\end{equation}
Here
\begin{enumerate}
\item[(i)] $0\leq u_i$ \;and \;$0\leq v_i$ \; for $1\leq i \leq k$.

\item[(ii)] $\displaystyle{\sum_{i=1}^k u_i =n-q}$ \; and \;
$\displaystyle{\sum_{i=1}^k v_i =n-q}$.

\item[(iii)] $\displaystyle{\sum_{i=1}^k i \cdot u_i =\sum_{i=1}^k i
\cdot v_i}$.
\end{enumerate}

The idea to introduce the bijection in \eqref{mon2} is explained 
as follows:
If $((a_1,\dots,a_n),(b_1,\dots,b_n))$ is an element of $J(n,k,q)$,
then 
\begin{align}
& a_1=\dots=a_q=0,\;\;b_1=\dots =b_q=0,  \label{2kk}\\
&1\leq a_{q+1}\leq  \dots \leq a_n\leq k, \;\;
1\leq b_{q+1}\leq \dots \leq b_n\leq k \label{mon3}\\
\text{and}\;\;& \sum_{i=1}^n a_i=\sum_{i=1}^n b_i.\label{2wx}
\end{align}
(See \eqref{2vv} for the reason why it can be written as \eqref{2kk} 
--\eqref{2wx}.) 
About \eqref{mon3}, $k$ is fixed, while $n$ can be arbitrarily large.
Hence we count the number of $a_j$'s or $b_j$'s
that are equal to $i$. This is the idea for \eqref{mon2}.

Now from the definition of $Q(k)$ in Definition \ref{14a}, \eqref{mon2}
clearly implies \eqref{x1}. 
This completes the proof of \eqref{x1}. 
\end{proof}

\begin{proof}[Completion of the proof of Theorem \ref{main1}]

Firstly, we prove item (i).

{\it Proof of \eqref{28a}.}
Recall from \eqref{three} that $T(n,1)=n+1$. Then
\begin{equation}\label{27v}
\Phi(1, z)=\sum_{n=1}^\infty (n+1)\, z^k 
= \frac{2z-z^2}{(1-z)^2}.
\end{equation}

{\it Proof of \eqref{10h}.}
Recall from \eqref{14as} that 
$$T(n,k)= \sum_{q=0}^n L_{Q(k)}(n-q).$$
Then
\begin{align*}
\Phi (k, z):=&\,\sum_{n=1}^\infty T(n,k) z^n\\
=&\, \sum_{n=1}^\infty \Bigl( \sum_{q=0}^n L_{Q(k)}(n-q) \Bigr) z^n\\
=&\, (L_{Q(k)}(0)+L_{Q(k)}(1)z+\dots) (1+z+z^2+\dots)-L_{Q(k)}(0)\\
=&\,\frac{\ehr_{Q(k)}(z)}{1-z}-1.
\end{align*}
Hence \eqref{14ee} holds. 
This completes the proof of Theorem \ref{main1} (i).

Secondly, since $\ehr_{\mathcal{P}}(z)$ is a rational function 
by \eqref{2}, Theorem \ref{main1} (ii) follows from the item (i) of the theorem. 
\end{proof}

\subsection{Proof of Theorem \ref{main2}}
\begin{proof}[Proof of \eqref{x3}]
We define the map $f:\underset{q=1}{\overset{n}{\coprod}} \;J(n,k,q) \to S(n-1,k)$ by 
$$f((a_1,\dots,a_n),(b_1,\dots,b_n))=((a_2,\dots,a_n),(b_2,\dots,b_n)).$$
We verify that $f$ is indeed a map to $S(n-1,k)$. 
To do this, we need to prove that
\begin{align}
&0\leq a_2\leq \dots \leq a_n \leq k, \;\;
0\leq b_2 \leq \dots \leq b_n  \leq k \label{191},\\
&|\{ i \in \{2,\dots, n\} \sbar a_i=0 \}|=|\{i\in \{2,\dots,n \} \sbar
b_i=0\}| \label{2s}\\
\text{and}\;\;& \sum_{i=2}^n a_i=\sum_{i=2}^n b_i.\label{192}
\end{align}

Since
$((a_1,\dots,a_n),(b_1,\dots,b_n))$ is an element of 
$\displaystyle{\underset{q=1}{\overset{n}{\coprod}} \;J(n,k,q)}$, 
we have
\begin{align}
&a_1=0, \;\; 0\leq a_2\leq \dots \leq a_n \leq k,\label{193a}\\
&b_1=0, \;\; 0\leq b_2 \leq \dots \leq b_n \leq k, \label {193b}\\
&|\{ i \in \{1,\dots, n\} \sbar a_i=0 \}|=|\{i\in \{1,\dots,n \} \sbar
b_i=0\}| \label{2t}\\
\text{and}\;\;&  \sum_{i=1}^n a_i=\sum_{i=1}^n b_i.\label{194}
\end{align}
It is clear that \eqref{193a}--\eqref{194} imply \eqref{191}--
\eqref{192}.
Hence $f$ is indeed a map to 
$S(n-1,k)$.
Since $f$ is clearly a bijection, \eqref{x3} holds.
\end{proof}

\begin{proof}[Proof of \eqref{x4}]
We define the map $f:J(n,k,0) \to  (k-1)P(n)  \cap \Z^{2n}$
by 
\begin{align*}
f((a_1,a_2,&\dots,a_n),(b_1,b_2,\dots,b_n))\\
&=((a_1-1,a_2-1,\dots,
a_n-1),(b_1-1,b_2-2,\dots,b_n-1)).
\end{align*}
We verify that $f$ is indeed a map to $(k-1)P(n)  \cap \Z^{2n}$.
To do this, we need to prove that
\begin{align}
&0\leq a_1-1\leq \dots \leq a_n-1 \leq k-1, \;\;
0\leq b_1-1 \leq \dots \leq b_n-1  \leq k-1 \label{181}\\
\text{and}\;\;& \sum_{i=1}^n (a_i-1)=\sum_{i=1}^n (b_i-1).\label{182}
\end{align}

Since
$((a_1,\dots,a_n),(b_1,\dots,b_n))$ is an element of 
$J(n,k,0)$, we have
\begin{align}
&1\leq a_1\leq \dots \leq a_n \leq k,\;\;
1\leq b_1 \leq \dots \leq b_n \leq k\label{183}\\
\text{and}\;\;&  \sum_{i=1}^n a_i=\sum_{i=1}^n b_i.\label{184}
\end{align}
It is clear that \eqref{183} implies \eqref{181}, and
\eqref{184} implies \eqref{182}.
Hence $f$ is indeed a map to 
$\displaystyle{ (k-1)P(n)  \cap \Z^{2n}}$.
Since $f$ is clearly a bijection, \eqref{x4} holds.
\end{proof}

\begin{proof}[Completion of the proof of Theorem \ref{main2}]

Firstly, we prove item (i).

{\it Proof of \eqref{28b}.} 
Recall from \eqref{three} that $T(1,k)=k+1$. 
Then we can compute
$\Psi(1,z)$ in the same way as in \eqref{27v}.

{\it Proof of \eqref{10hk}.} 
By \eqref{x2}, \eqref{x3} and \eqref{x4}, we have 
$$T(n,k)= T(n-1,k)+ L_{P(n)}(k-1) \;\;
\text{for $k\geq 2$}.$$
Hence
\begin{align}
\Psi (n, z):=&\,\sum_{k=1}^\infty T(n,k) z^k \notag\\
=&\, T(n,1)z+ \sum_{k=2}^\infty T(n,k) z^k \notag \\
=&\, T(n,1)z+\Bigl(\sum_{k=2}^\infty T(n-1,k) z^k+
 \sum_{k=2}^\infty L_{P(n)}(k-1) z^k\Bigr)\notag\\ 
=&\, T(n,1)z+\sum_{k=2}^\infty T(n-1,k)z^k+ z\cdot \sum_{s=1}^\infty L_{P(n)}(s) z^s. \label{app}
\end{align}
Note that
\begin{align*}
&\,T(n,1)= n+1=T(n-1,1)+1 \;\;\text{(see \eqref{three}) and}\\
&\,\sum_{s=1}^\infty L_{P(n)}(s) z^s=\sum_{s=0}^\infty L_{P(n)}(s) z^s
-L_{P(n)}(0)=
\ehr_{P(n)}(z)-1.
\end{align*}
Hence
\begin{align*}
\eqref{app}=&\, \Bigl(\sum_{k=1}^\infty T(n-1,k)z^k\Bigr)+z+z\cdot \ehr_{P(n)}(z)-z\\
=&\, \Psi(n-1, z)+z\cdot \ehr_{P(n)}(z).
\end{align*}
This completes the proof of Theorem \ref{main2} (i).

Secondly, we can prove Theorem \ref{main2} (ii) by applying 
induction on $n$ to the item (i) of the theorem. In doing so, we use the fact that
$\ehr_{\mathcal{P}}(z)$ is a rational function. 
\end{proof}

\subsection{Proofs of Theorems \ref{ex1} and \ref{ex2}}

\begin{proof}[Proof of Theorem \ref{ex1}]
Item (i) has already been proved in \eqref{27v}.
About items (ii)--(viii), recall that
$\ehr_{P(n)} (z)$ for $1\leq n \leq 7$ are determined 
in Proposition \ref{sat1}. Substituting the results into \eqref{10h}, 
the items follow.
\end{proof}

\begin{remark}\label{rr}
We have deduced Theorem \ref{ex1} (ii) from Theorem \ref{main1} (i).
The result agrees
with the direct computation using the fact that $\displaystyle{T(n,2)={n+2 \choose 2}}$,
which is given in \eqref{three}. 
More precisely,
$$\Phi (2, z):=\sum_{n=1}^\infty {n+2 \choose 2}z^n=
\frac{3z-3z^2+z^3}{(1-z)^3}.$$
\end{remark}

\begin{proof}[Proof of Theorem \ref{ex2}]
The theorem can be proved in the same way as in Theorem \ref{ex1}.
\end{proof}

\subsection{Proof of Corollary \ref{cor1}}
\begin{proof}[Proof of Corollary \ref{cor1} (i)] \quad

{\it (a) Proofs of the recurrence relations in 
\seqnum{A203286}--\seqnum{A203290}.} \;
In Lemma \ref{sunfg}, we set $p(z):= \text{\rm N}(\Phi(k,z))$,
$q(z):= \text{\rm D}(\Phi(k,z))$ and $d:= \deg (\text{\rm D}(\Phi(k,z)))$.
Using the information on $\text{\rm D}(\Phi(k,z))$ given in Theorem \ref{ex1}, we obtain the recurrence relations. In doing so, we can also specify the range 
$m>\deg (p(z))$ in Lemma \ref{sunfg} because we know
$\deg (\text{\rm N}(\Phi (k,z)))$ in Theorem \ref{ex1}.

For example, we prove the
case $T(n,4)$, i.e., the OEIS entry \seqnum{A203287}. By Theorem \ref{ex1} (iv),
$$\text{\rm D}(\Phi(4, z))=1-4 z+4 z^2+3 z^3-6 z^4+6
   z^7-3 z^8-4 z^9+4
   z^{10}-z^{11}.$$
Hence
\begin{align*}
T(n,4)=&\,4\,T(n-1,4)-4T(n-2,4)-3\,T(n-3,4)+6\,T(n-4,4)\\
&\,-6\,T(n-7,4)+3\,T(n-8,4)+
4\,T(n-9,4)-4\,T(n-10,4)\\
&\,+T(n-11,4) \quad \text{for $n \geq 12$}.
\end{align*}

{\it (b) Proofs of the generating functions in 
\seqnum{A203286} and \seqnum{A203287}.} \;
The assertions are clear because the generating functions conjectured in \seqnum{A203286} and \seqnum{A203287}
are consistent with those in Theorem \ref{ex1} (iii) and (iv). 

{\it (c) Proofs of the recurrence relations in \seqnum{A203292}--\seqnum{A203297}.}\;\;
The assertions are proved in the same way as (a) above.

{\it (d) Proofs of the generating functions in 
\seqnum{A203292} and \seqnum{A203293}.} \;
The assertion are proved in the same way as (b) above. 
\end{proof}

\begin{proof}[Proof of Corollary \ref{cor1} (ii)]
The item is clear because Table \ref{table1} does not contain the 
case for $T(n,8)$.
\end{proof}

\section{Conclusions}
For positive integers $n$ and $k$, we define the positive integer $T(n,k)$  as in Definition \ref{ap30a}. 
We try to obtain the recurrence relations for the sequences
\begin{equation}\label{rec}
(T(1,k), T(2,k), \dots)
\quad \text{and}\quad
(T(n,1), T(n,2),\dots). 
\end{equation}
For this purpose, we define the generating functions by
$$\Phi (k, z):= \sum_{n=1}^\infty T(n,k)z^n\;\; \text{and}
\;\; \Psi (n, z):= \sum_{k=1}^\infty T(n,k)z^k.$$
In Theorems \ref{main1} and \ref{main2}, we have proved formulas
which represent $\Phi(k, z)$ and $\Psi(n, z)$ in terms of
the Ehrhart series of the polytopes $P(n)$.
Using the formulas, we have computed $\Phi(k, z)$ for $k\leq 8$
and $\Psi (n, z)$ for $n\leq 7$. 
This implies the following three new results: 

(i) We have proved that Hardin's conjectures
about \eqref{rec}
for $k\leq 7$ or $n\leq 7$
(see the OEIS entries \seqnum{A203286}
--\seqnum{A203297}) are true.

(ii) In the course of the proof, we have shown that
the recurrence relations are closely related to
the denominators of the Ehrhart series of the polytopes $P(n)$.

(iii) Our result for $\Phi (8, z)$ is a new result that
is not included in the OEIS. 
As long as $\ehr_{P(n)}(z)$ can be computed for large $n$,
we obtain the generating functions
$\Phi(k, z)$ and $\Psi(n, z)$ with mathematical rigor.
This leads to obtaining the recurrence relations 
for the sequences in \eqref{rec}.

\bigskip
\hrule
\bigskip

\noindent 2020 {\it Mathematics Subject Classification}:
Primary 05A15.

\noindent \emph{Keywords: } pairs of integer sequences, generating function,
recurrence relation, Hardin's conjectures, Ehrhart theory, polytope.
\bigskip
\hrule
\bigskip

\noindent (Concerned with sequences
\seqnum{A071009}
\seqnum{A131941}
\seqnum{A203286},
\seqnum{A203287},
\seqnum{A203288},
\seqnum{A203289},
\seqnum{A203290},
\seqnum{A203291},
\seqnum{A203292},
\seqnum{A203293},
\seqnum{A203294},
\seqnum{A203295},
\seqnum{A203296}, and
\seqnum{A203297}.)

\bigskip
\hrule
\bigskip

\vspace*{+.1in}
\noindent
Received ;
revised versions received  ; ; .
Published in {\it Journal of Integer Sequences}, .

\bigskip
\hrule
\bigskip

\noindent
Return to \href{https://cs.uwaterloo.ca/journals/JIS/}{Journal of Integer Sequences home page}.
\vskip .1in

\end{document}